\documentclass[12pt,a4paper]{amsart}
\usepackage{amsmath,amssymb,amsfonts, float}
\usepackage[all]{xy}
\usepackage{caption}
\usepackage{enumerate}
\usepackage{mathpazo}
\usepackage{a4wide}

\usepackage{bm}
\usepackage{graphicx}
\usepackage[breaklinks=true]{hyperref}

\usepackage{xcolor}
\usepackage{multicol}
\usepackage{tabularx}

\usepackage{hyperref}
\usepackage[capitalize]{cleveref}

\usepackage[normalem]{ulem}

\newtheorem{thm}{Theorem}[section] 
\newtheorem*{thm*}{Theorem} 
\newtheorem{prop}[thm]{Proposition}

\newtheorem{cor}[thm]{Corollary}

\theoremstyle{definition}

\newtheorem{rem}[thm]{Remark}

\DeclareMathOperator{\Z}{\mathbb{Z}}

    \DeclareFontFamily{U}{wncy}{}
    \DeclareFontShape{U}{wncy}{m}{n}{<->wncyr10}{}
    \DeclareSymbolFont{mcy}{U}{wncy}{m}{n}
    \DeclareMathSymbol{\Sha}{\mathord}{mcy}{"58}

\numberwithin{equation}{section}

\DeclareSymbolFont{bbold}{U}{bbold}{m}{n}
\DeclareSymbolFontAlphabet{\mathbbold}{bbold}

\begin{document}

\title{Ramanujan ring graphs}
\author{Tung T. Nguyen and Ankush Moolky}
\address{Department of Mathematics, Elmhurst University, Illinois, USA}
 \email{tung.nguyen@elmhurst.edu}
 \address{Department of Mathematics, Elmhurst University, Illinois, USA}
 \email{amool0337@365.elmhurst.edu}
\maketitle
\begin{abstract}
Ring graphs arise in a variety of mathematical models. In this article, we derive an explicit formula for their adjacency eigenvalues and use it to establish conditions under which a ring graph is Ramanujan.
\end{abstract}

\maketitle
\section{Introduction}
Circulant graphs have been widely studied in the literature \cite{Davis1979, saxena2007parameters, Vilfred2004}. These kinds of graphs connect various standard and fundamental concepts in mathematics including exponential sums, linear algebra, discrete Fourier transforms, and graph theory. Let us briefly recall its definition.

Let $N$ be a positive integer, and let $\Z_N$ be the ring of integers modulo $N$. Let $S$ be a subset of $\Z_N$ such that $S=-S$ and $0\notin S$. The circulant graph $\Gamma(\Z_N,S)$ is defined as follows.
\begin{enumerate}
    \item The vertex set of $\Gamma(\Z_N,S)$ is $\Z_N$. 
    \item Two vertices $u$ and $v$ are adjacent if and only if $u-v\in S$.
\end{enumerate}
By their definition, the adjacency matrix of a circulant graph is necessarily a circulant matrix with respect to the natural ordering of their vertices. 

Among circulant graphs, ring graphs play a fundamental role as they model various real-life networks. For example, imagine a group of $20$ students sitting around a round table. Each student can communicate with the three students to their left and the three students to their right, for a total of six. This gives the circulant graph on $\Z_{20}$ with $S=\{\pm 1,\pm 2,\pm 3\}$, which we denote by $R_{20}(3)$.

\begin{figure}[!htb]
\centering
\includegraphics[width=0.3\linewidth]{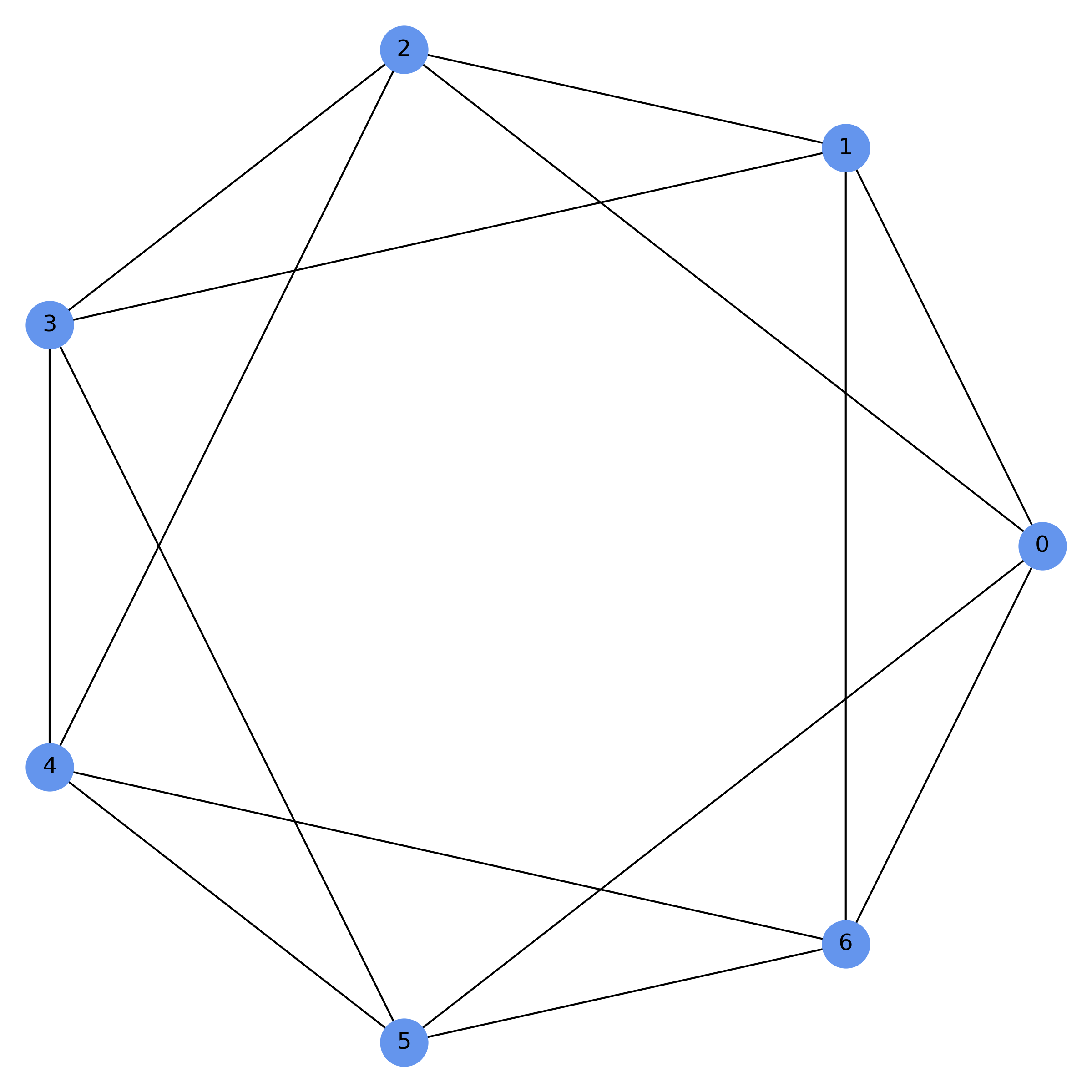}
\caption{The ring graph $R_7(2)$.}
\label{fig:join}
\end{figure}

More generally, let $N$ and $k$ be positive integers with $k\leq N$. The ring graph $R_N(k)$ is defined as follows.
\begin{enumerate}
    \item The vertex set of $R_N(k)$ is $\{0,1,\ldots,N-1\}$.
    \item Two distinct vertices $i$ and $j$ are adjacent if and only if
    $\min\{|i-j|,N-|i-j|\}\leq k$.
\end{enumerate}
As in the example above, we can visualize $R_N(k)$ by placing $N$ points in order around a circle. Two distinct points are adjacent if we can get from one to the other in at most $k$ steps around the circle. Note that if $2k\geq N-1$, then $R_N(k)$ is the complete graph on $N$ vertices. Therefore, we will often assume that $2k<N-1$. \cref{fig:join} below provides an example for the ring graph $R_{7}(2).$

Ring graphs also arise in the study of small-world networks: Watts and Strogatz \cite{WattsStrogatz1998} started with a ring graph and randomly rewired some of its edges. They showed that even a small amount of rewiring can greatly shorten the average distance between vertices while keeping much of the local clustering. Additionally, ring graphs also provide a simple setting for studying how the choice of network affects its dynamics. Wiley, Strogatz, and Girvan in \cite{WileyStrogatzGirvan2006} used a ring of coupled oscillators to study how the number of neighbors affects the likelihood of synchronization. To give another example, Budzinski et al.~\cite{BudzinskiEtAl2022} studied the Kuramoto model on  ring graphs. More specifically, using the structural properties of ring graphs, they studied traveling waves and described how a small perturbation can drive the network to synchrony.

In this work, we calculate the explicit formula for the eigenvalues of the ring graph $R_{N}(k)$. We will then use this description together with some standard limits in calculus to find the conditions for $R_{N}(k)$ to be Ramanujan (we refer the reader to  Section \ref{sec:ramanujan} for the precise definition of a Ramanujan graph). We summarize below our main results. 
\begin{thm*}

Let $R_N(k)$ be a ring graph. Then, we have the following statements.
\begin{enumerate}
    \item For every $N\ge 3$, the graph $R_N(1)$ is Ramanujan.

    \item Fix $0<\epsilon<1$. If $k=k(N)$ satisfies
    $1<k<N/2$ and $k=O(N^{1-\epsilon})$, then $R_N(k)$ is not
    Ramanujan for all sufficiently large $N$.

    \item There exists a smallest positive integer $\rho(N)$
    such that $R_N(k)$ is Ramanujan for every integer $k$ with
    $\rho(N)\le k<N/2$. Furthermore, for all sufficiently large $N$,
    
   \[
 \left\lfloor \frac{N-1}{2}-\sqrt{N-3}\right\rfloor + 1 \leq \rho(N)\le \left\lceil \frac{N}{2}-\sqrt{N}+1\right\rceil.
\]
    In particular, these bounds leave at most three possible
    integer values for $\rho(N)$.
\end{enumerate}
\end{thm*}

\section{Spectra of ring graphs} 
In this section, we describe the spectra of $R_{N}(k)$ explicitly. Our calculation follows from theory of circulant matrices as well as the theory of discrete Fourier transform.  More precisely, our calculation follows from an elegant theory for the spectra of circulant graphs. To
illustrate it, let us consider a general $3\times 3$ circulant matrix
\[
A=
\begin{bmatrix}
a_0 & a_1 & a_2\\
a_2 & a_0 & a_1\\
a_1 & a_2 & a_0
\end{bmatrix}.
\]
Let $z$ be a complex number such that $z^3=1$, and set
$v_z=(1,z,z^2)^{\mathsf T}$. Since $z^3=1$ and $z^4=z$, we have
\begin{align*}
Av_z
&=
\begin{bmatrix}
a_0+a_1z+a_2z^2\\
a_2+a_0z+a_1z^2\\
a_1+a_2z+a_0z^2
\end{bmatrix}
=
\begin{bmatrix}
a_0+a_1z+a_2z^2\\
a_0z+a_1z^2+a_2z^3\\
a_0z^2+a_1z^3+a_2z^4
\end{bmatrix} = (a_0+a_1z+a_2z^2)
\begin{bmatrix}
1\\ z\\ z^2
\end{bmatrix}.
\end{align*}
Thus $v_z$ is an eigenvector of $A$ with eigenvalue
$a_0+a_1z+a_2z^2$.

In general, this idea applies for a general circulant matrix. In fact, we have the following circulant diagonalization theorem. 

\begin{thm}[Circulant diagonalization, \cite{Davis1979}]
Let $A$ be an $N\times N$ circulant matrix with first row
$[a_0,a_1,\ldots,a_{N-1}]$, where each subsequent row is obtained by
cyclically shifting the preceding row one position to the right.
For each complex number $z$ satisfying $z^N=1$, the vector
$v_z=[1,z,z^2,\ldots,z^{N-1}]^{\mathsf T}$ 
is an eigenvector of $A$ with eigenvalue $\lambda_z=\sum_{j=0}^{N-1}a_jz^j.$ 
Furthermore, as $z$ ranges over the $N$th roots of unity, the vectors $v_z$ form
an orthogonal basis of $\mathbb{C}^N$. 
\end{thm}
Consequently, we have the following property. 
\begin{prop} \label{prop:general_spectra}
Let $G=\Gamma(\Z_N, S)$ be a circulant graph. Then, the eigenvalues of $G$ are indexed as follows
\[ \lambda_z = \sum\limits_{s \in S} z^s, \] 
where $z$ runs over the set of all $N$th roots of unity. 
\end{prop}

We will now use Proposition \ref{prop:general_spectra} to give an explicit description for the spectra of the ring graph $R_N(k).$

\begin{prop} \label{prop:spectra_ring}
Let $R_N(k)$ be the ring graph of degree $2k$ with $2k<N$. For
$j=0,1,\ldots,N-1$, let $\theta=2\pi j/N$ and $z=e^{i\theta}$. The
eigenvalue of $R_N(k)$ corresponding to $z$ is
\[
\lambda_z=\lambda_j=
\begin{cases}
2k, & j=0,\\[4pt]
\displaystyle
\frac{\sin\left(\frac{(2k+1)\theta}{2}\right)}
     {\sin\left(\frac{\theta}{2}\right)}-1, & 1\le j\le N-1.
\end{cases}
\]
\end{prop}

\begin{proof}
The connection set of $R_N(k)$ is
$S=\{\pm1,\pm2,\ldots,\pm k\}$. By the circulant diagonalization
theorem and De Moivre's theorem,
\begin{align*}
\lambda_z
&=\sum_{s\in S}z^s
 =\sum_{\ell=1}^{k}\bigl(z^\ell+z^{-\ell}\bigr)\\
&=2\sum_{\ell=1}^{k}\operatorname{Re}(z^\ell)
 =2\sum_{\ell=1}^{k}\cos(\ell\theta).
\end{align*}
If $j=0$, then $\theta=0$ and each cosine is $1$, so $\lambda_0=2k$.
For the rest of the proof, assume $1\le j\le N-1$, so $z\ne1$.

Set
\begin{align*}
L_1&=\sum_{\ell=1}^{k}\cos(\ell\theta)
 =\cos(\theta)+\cos(2\theta)+\cdots+\cos(k\theta),\\
L_2&=\sum_{\ell=1}^{k}\sin(\ell\theta)
 =\sin(\theta)+\sin(2\theta)+\cdots+\sin(k\theta).
\end{align*}
Combining these sums and applying the geometric series formula gives
\begin{align*}
L_1+iL_2
&=\sum_{\ell=1}^{k}
  \bigl(\cos(\ell\theta)+i\sin(\ell\theta)\bigr)\\
&=z+z^2+\cdots+z^k
 =z\frac{z^k-1}{z-1}.
\end{align*}

We simplify the quotient using the double-angle identities for sine
and cosine. Write $\alpha=\theta/2$ and $\beta=k\theta/2$. Then
\begin{align*}
\frac{z^k-1}{z-1}
&=\frac{\cos(k\theta)+i\sin(k\theta)-1}
        {\cos(\theta)+i\sin(\theta)-1} = \frac{1-2\sin^2\beta+2i\sin\beta\cos\beta-1}
        {1-2\sin^2\alpha+2i\sin\alpha\cos\alpha-1}\\
&=\frac{-\sin^2\beta+i\sin\beta\cos\beta}
        {-\sin^2\alpha+i\sin\alpha\cos\alpha} = \frac{\sin\beta\cos\beta+i\sin^2\beta}
        {\sin\alpha\cos\alpha+i\sin^2\alpha}\\
&=\frac{\sin\left(\frac{k\theta}{2}\right)}
        {\sin\left(\frac{\theta}{2}\right)}
  \left(
    \cos\left(\frac{(k-1)\theta}{2}\right)
    +i\sin\left(\frac{(k-1)\theta}{2}\right)
  \right).
\end{align*}
In the second line, we divided the numerator and denominator by $i$.
The last line follows from the angle subtraction identities.

Multiplying by $z=\cos(\theta)+i\sin(\theta)$ and using the angle
addition identities gives
\[
L_1+iL_2
=\frac{\sin\left(\frac{k\theta}{2}\right)}
       {\sin\left(\frac{\theta}{2}\right)}
 \left(
   \cos\left(\frac{(k+1)\theta}{2}\right)
   +i\sin\left(\frac{(k+1)\theta}{2}\right)
 \right).
\]
Taking real parts and using
$2\sin A\cos B=\sin(A+B)+\sin(A-B)$, we obtain
\begin{align*}
L_1
&=\frac{\sin\left(\frac{k\theta}{2}\right)
         \cos\left(\frac{(k+1)\theta}{2}\right)}
        {\sin\left(\frac{\theta}{2}\right)}= \frac{\sin\left(\frac{(2k+1)\theta}{2}\right)
         +\sin\left(-\frac{\theta}{2}\right)}
        {2\sin\left(\frac{\theta}{2}\right)} = \frac{\sin\left(\frac{(2k+1)\theta}{2}\right)}
        {2\sin\left(\frac{\theta}{2}\right)}-\frac12.
\end{align*}
Therefore,
\[
\lambda_j=2L_1
=\frac{\sin\left(\frac{(2k+1)\theta}{2}\right)}
       {\sin\left(\frac{\theta}{2}\right)}-1.
\]
\end{proof}
\begin{rem}
    After the completion of this paper, we learned that the same result was obtained in \cite{sander}. 
\end{rem}
In the next section, we use
the above formula to bound the absolute values of its nontrivial
eigenvalues to determine whether $R_N(k)$ is Ramanujan. 

\section{Ramanujan circulant graphs} \label{sec:ramanujan}

Let $G$ be a $d$-regular graph on $N$ vertices, and let
\[
\operatorname{Spec}(G)=\{\mu_1,\ldots,\mu_N\},
\qquad
d=\mu_1\ge \mu_2\ge\cdots\ge\mu_N\ge -d,
\]
where the eigenvalues are listed with multiplicity. The graph $G$
is called \emph{Ramanujan} if every eigenvalue $\mu_j$ with
$|\mu_j|<d$ satisfies
\[
|\mu_j|\le 2\sqrt{d-1}.
\]
For a connected $d$-regular graph, $d$ is a simple eigenvalue, and
$-d$ is an eigenvalue if and only if the graph is bipartite. The
following proposition determines when $-2k$ occurs in the spectrum
of $R_N(k)$.

\begin{prop}
For $1\le k<N/2$, the ring graph $R_N(k)$ is bipartite if and only
if $N$ is even and $k=1$.
\end{prop}

\begin{proof}
Let $S=\{\pm1,\ldots,\pm k\}$ be the connection set of $R_N(k)$.
Suppose that $R_N(k)$ is bipartite. By the bipartiteness criterion
for Cayley graphs \cite[Proposition~2.6]{bipartite_cayley}, there
exists an index-two subgroup $H$ of $\mathbb{Z}_N$ such that
$H\cap S=\varnothing$. Since $\mathbb{Z}_N$ is cyclic, $N$ must be
even and $H=\langle 2\rangle$. If $k\ge 2$, then $2\in H\cap S$,
a contradiction. Hence $k=1$.

Conversely, suppose that $N$ is even and $k=1$. Every edge joins
vertices that differ by $\pm1$ modulo $N$, so the even and odd
residue classes form a bipartition of $R_N(1)$.
\end{proof}
When $k=1$, we have the following 
\begin{prop}
The ring graph $R_N(1)$ is Ramanujan for every $N\ge 3$.
\end{prop}

\begin{proof}
Setting $k=1$ in the eigenvalue formula
$\lambda_j=2\sum_{\ell=1}^{k}\cos(2\pi j\ell/N)$ gives
\[
\lambda_j=2\cos\left(\frac{2\pi j}{N}\right),
\qquad j=0,1,\ldots,N-1.
\]
Since $|\cos(\theta)|\le 1$, every eigenvalue satisfies
$|\lambda_j|\le 2$. The graph $R_N(1)$ is $2$-regular, so its
Ramanujan bound is $2\sqrt{2-1}=2$. In particular, every nontrivial
eigenvalue satisfies the bound.
\end{proof}
From now on, assume that $1<k<N/2$. Our numerical data suggest
that, for each $N$, there is a threshold $\rho(N)$ such that
$R_N(k)$ is Ramanujan whenever $k\ge \rho(N)$. One of our main goals in this article is to determine this value precisely. 

We begin with a general sufficient condition for circulant graphs.

\begin{prop} \label{prop:lower_bound}
Let $S$ be a symmetric generating subset of
$\mathbb{Z}_N\setminus\{0\}$. If
\[
|S|\ge N-2\sqrt{N}+2,
\]
then the circulant graph $\operatorname{Cay}(\mathbb{Z}_N,S)$ is
Ramanujan.
\end{prop}

\begin{proof}
By the circulant diagonalization theorem, the eigenvalue
corresponding to an $N$th root of unity $z$ is
\[
\lambda_z=\sum_{s\in S}z^s.
\]
Since $|z^s|=1$ for every $s$, the triangle inequality gives
\[
|\lambda_z|
=\left|\sum_{s\in S}z^s\right|
\le \sum_{s\in S}|z^s|
=|S|.
\]

Now suppose that $z\ne 1$. Since $z^N=1$, the geometric series
formula gives
\[
\sum_{s\in\mathbb{Z}_N}z^s
=1+z+\cdots+z^{N-1}
=\frac{1-z^N}{1-z}
=0.
\]
Writing $S^c=\mathbb{Z}_N\setminus S$, we obtain
\[
\sum_{s\in S}z^s+\sum_{s\in S^c}z^s=0.
\]
Therefore,
\[
|\lambda_z|
=\left|\sum_{s\in S^c}z^s\right|
\le \sum_{s\in S^c}|z^s|
=N-|S|.
\]

The graph has degree $|S|$, and $\lambda_0=|S|$ for the root
$z=1$. Since $S$ generates $\mathbb{Z}_N$, the graph is connected,
so every nontrivial eigenvalue comes from a root $z\ne 1$.
It therefore suffices to require
\[
N-|S|\le 2\sqrt{|S|-1}.
\]
Both sides are nonnegative, so squaring and completing the square
gives
\begin{align*}
N-|S|\le 2\sqrt{|S|-1}
&\iff (N-|S|)^2\le 4(|S|-1)\\
&\iff |S|^2-(2N+4)|S|+N^2+4\le 0\\
&\iff \bigl(|S|-(N+2)\bigr)^2
      \le (N+2)^2-N^2-4\\
&\iff (N+2-|S|)^2\le 4N\\
&\iff N+2-|S|\le 2\sqrt{N}\\
&\iff |S|\ge N-2\sqrt{N}+2.
\end{align*}
\end{proof}
We have the following immediate corollary. 

\begin{cor} \label{cor:upper-bound}

For the ring graph $R_N(k)$, we have $|S|=2k$. Hence $R_N(k)$ is
Ramanujan whenever
\[
k\ge \left\lceil \frac{N}{2}-\sqrt{N}+1\right\rceil
\qquad\text{and}\qquad 1<k<N/2.
\]
\end{cor}

Proposition~\ref{prop:lower_bound} shows that $R_N(k)$ is Ramanujan
when $k$ is sufficiently large relative to $N$. As a result, there exists a smallest number $\rho(N)$ such that for all $k \geq \rho(N)$, $R_{N}(k)$ is Ramanujan. Furthermore,  Proposition~\ref{prop:lower_bound} implies the following. 
\begin{prop}
We have the following upper bound 
\[ \rho(N) \leq  \left\lceil \frac{N}{2}-\sqrt{N}+1 \right\rceil .\]

\end{prop}

Since $R_N(1)$ is
always Ramanujan and $R_N(k)$ is also Ramanujan if $k \geq \rho(N)$, a natural question is whether the Ramanujan property
can also hold for small values of $k>1$. The next proposition shows
that if $k=O(N^{1-\epsilon})$ for some fixed $0<\epsilon<1$, then
$R_N(k)$ is not Ramanujan for all sufficiently large $N$.
\begin{prop}
Fix $0<\epsilon<1$, and let $k=k(N)$ be an integer satisfying
$1<k<N/2$ and $k=O(N^{1-\epsilon})$. Then there exists a natural
number $M$ such that $R_N(k)$ is not Ramanujan for every $N\ge M$.
\end{prop}

\begin{proof}
Consider the eigenvalue $\lambda_1$ corresponding to
$z=e^{2\pi i/N}$. By the eigenvalue formula for $R_N(k)$,
\[
\lambda_1
=\frac{\sin\left(\frac{(2k+1)\pi}{N}\right)}
       {\sin\left(\frac{\pi}{N}\right)}-1.
\]
Since $k=O(N^{1-\epsilon})$, both $\pi/N$ and $(2k+1)\pi/N$ tend
to zero as $N\to\infty$. Therefore,
\[
\frac{\lambda_1+1}{2k+1}
=
\frac{\sin\left(\frac{(2k+1)\pi}{N}\right)}
     {\frac{(2k+1)\pi}{N}}
\cdot
\frac{\frac{\pi}{N}}{\sin\left(\frac{\pi}{N}\right)}
\longrightarrow 1.
\]
It follows that
\[
\frac{\lambda_1}{2k}-1
=\frac{2k+1}{2k}
 \left(\frac{\lambda_1+1}{2k+1}-1\right)
\longrightarrow 0,
\]
because $(2k+1)/(2k)$ is bounded.

For every integer $k\ge 2$, we have
\[
\frac{2\sqrt{2k-1}}{2k}
=\sqrt{1-\left(1-\frac{1}{k}\right)^2}
\le \frac{\sqrt{3}}{2}<1.
\]
Thus, for all sufficiently large $N$,
\[
\frac{\lambda_1}{2k}>\frac{\sqrt{3}}{2}
\ge \frac{2\sqrt{2k-1}}{2k}.
\]
Since $k>1$, the graph is connected and nonbipartite, so
$\lambda_1$ is a nontrivial eigenvalue. The inequality
$\lambda_1>2\sqrt{2k-1}$ shows that $R_N(k)$ is not Ramanujan.
\end{proof}

Using this circle of ideas about the size of $\lambda_1$, we can now find a lower bound for $\rho(N).$

\begin{prop}\label{prop:upper_bound}
Suppose that $k=k(N)$ satisfies $1<k<N/2$ and
$N-(2k+1)=O(\sqrt N)$. If
\[
k \leq \frac{N-1}{2}-\sqrt{N-3},
\]
then $R_N(k)$ is not Ramanujan for all sufficiently large $N$.
Consequently, for all sufficiently large $N$,
\[ \rho(N) > \frac{N-1}{2}-\sqrt{N-3}
\qquad\Longleftrightarrow\qquad
\rho(N) \ge \left\lfloor \frac{N-1}{2}-\sqrt{N-3}\right\rfloor + 1 .\] 
\end{prop}

\begin{proof}
We again use the eigenvalue $\lambda_1$, corresponding to
$z=e^{i\theta}$ with $\theta=2\pi/N$. Since $\sin(\pi-t)=\sin t$,
\begin{align*}
\lambda_1
&=\frac{\sin\left(\frac{(2k+1)\theta}{2}\right)}
        {\sin\left(\frac{\theta}{2}\right)}-1 = \frac{\sin\left(\frac{(N-2k-1)\theta}{2}\right)}
        {\sin\left(\frac{\theta}{2}\right)}-1.
\end{align*}
We look for $k$ such that $N-2k-1=O(\sqrt N)$. In this case,  the angle
$(N-2k-1)\theta/2$ is $O(N^{-1/2})$. Using
$\sin t=t+O(t^3)$ as $t\to0$, we obtain
\[
\frac{\sin\left(\frac{(N-2k-1)\theta}{2}\right)}
     {\sin\left(\frac{\theta}{2}\right)}
=N-2k-1+O(N^{-1/2}).
\]
Thus $\lambda_1-(N-2k-2)\to0$ as $N\to\infty$. In particular,
\[
\lambda_1>(N-2k-2)-1=N-2k-3
\]
for all sufficiently large $N$.

Let $\delta=N-2k-3$. Then $2k-1=N-\delta-4$, and the assumption
$k\le \frac{N-1}{2}-\sqrt{N-3}$ gives $\delta\ge 2\sqrt{N-3}-2>0$.
We have
\begin{align*}
\delta\ge 2\sqrt{2k-1}
&\iff \delta\ge 2\sqrt{N-\delta-4}\\
&\iff \delta^2\ge 4(N-\delta-4)\\
&\iff \delta^2+4\delta\ge 4N-16\\
&\iff (\delta+2)^2\ge 4N-12\\
&\iff \delta+2\ge 2\sqrt{N-3}\\
&\iff N-2k-1\ge 2\sqrt{N-3}\\
&\iff k\le\frac{N-1}{2}-\sqrt{N-3}.
\end{align*}
Therefore $\lambda_1>\delta\ge 2\sqrt{2k-1}$. Since $k>1$,
the graph is connected and nonbipartite, so $\lambda_1$ is
nontrivial and $R_N(k)$ is not Ramanujan.
\end{proof}
By Proposition \ref{prop:lower_bound} and Proposition \ref{prop:upper_bound}, we have 
\begin{thm} \label{cor:sandwich}
For all sufficiently large $N$,
\[
 \left\lfloor \frac{N-1}{2}-\sqrt{N-3}\right\rfloor + 1 \leq \rho(N)\le \left\lceil \frac{N}{2}-\sqrt{N}+1\right\rceil.
\]
In particular,
\[
\rho(N)=\frac{N}{2}-\sqrt{N}+O(1)
\qquad\text{as }N\to\infty.
\]
\end{thm}

For each $N$, define
\[
L(N)=\left\lfloor \frac{N-1}{2}-\sqrt{N-3}\right\rfloor+1,
\qquad
U(N)=\left\lceil \frac{N}{2}-\sqrt{N}+1\right\rceil .
\]
By Theorem \ref{cor:sandwich}, we know that 
$L(N)\le \rho(N)\le U(N)$ for all sufficiently large $N$. The table below provides the values of $L(N), \rho(N), U(N)$ for various values of $N.$  

We can see that both bounds are quite sharp. 
\begin{table}[ht]
\centering
\begin{tabular}{|r|rrr|}
\hline
$N$ & $L(N)$ & $\rho(N)$ & $U(N)$ \\
\hline
   50 &   18 &   18 &   19 \\
  100 &   40 &   40 &   41 \\
  150 &   63 &   63 &   64 \\
  199 &   86 &   86 &   87 \\
  250 &  109 &  109 &  111 \\
  299 &  132 &  132 &  134 \\
  500 &  228 &  228 &  229 \\
  999 &  468 &  469 &  469 \\
 1000 &  468 &  469 &  470 \\
 1024 &  480 &  481 &  481 \\
 1603 &  762 &  762 &  763 \\
 2025 &  968 &  968 &  969 \\
 2500 & 1200 & 1201 & 1201 \\
10000 & 4900 & 4901 & 4901 \\
\hline
\end{tabular}
\caption{Numerically computed Ramanujan thresholds and the values
of the bounding formulas for selected $N$.}
\label{tab:ramanujan_thresholds}
\end{table}

\section*{Acknowledgements}
This paper grew out of a senior capstone project at Elmhurst University. We wanted the project to be fun, challenging, and manageable. We developed the main proof ideas ourselves, and Ankush wrote most of the proofs. We used AI to proofread the manuscript and double-check calculations. We thank the Department of Mathematics at Elmhurst University for providing a welcoming environment for this work. We are especially grateful to Professor Abigail Hoit for her encouragement and for handling the administrative arrangements. This work was supported in part by the Elmhurst University Small Research Fund.

\end{document}